\documentclass[reqno]{amsart}

\usepackage{etoolbox}
\usepackage[dvipsnames]{xcolor}
\usepackage[
  xetex,
  papersize={6.5in,9.45in},
  hmarginratio={1:1},
  scale={0.8,0.9},
  includeheadfoot
]{geometry}
\usepackage{setspace}
\usepackage{mathtools}

\usepackage{stmaryrd}
\usepackage[
  warnings-off={mathtools-colon,mathtools-overbracket}]{unicode-math}
\let\dfn\emph
\setoperatorfont{\textup}

\AfterEndPreamble{%
  \let\phi\varphi%
  \let\epsilon\varepsilon%
  \let\geq\geqslant%
  \let\leq\leqslant%
}
\newcommand{\blank}{\mathord{-}}
\NewDocumentCommand\pair{O{\blank, \blank}}{\langle#1\rangle}

\newcommand{\tb}{\textup{b}}

\newcommand{\uD}{\symup{D}}

\newcommand{\uL}{\symup{L}}
\newcommand{\uR}{\symup{R}}

\newcommand{\NN}{\symbb{N}}
\newcommand{\ZZ}{\symbb{Z}}

\let\aa\relax
\newcommand{\aa}{\symfrak{a}}
\newcommand{\bb}{\symfrak{b}}
\newcommand{\pp}{\symfrak{p}}

\newcommand{\mm}{\symfrak{m}}

\newcommand{\id}{\textup{id}}
\newcommand{\op}{\textup{op}}
\newcommand{\opp}[1]{{#1}^{\op}}

\DeclareMathOperator{\im}{im}
\let\lim\relax
\DeclareMathOperator*{\lim}{lim}

\DeclareMathOperator{\Hom}{Hom}
\DeclareMathOperator{\gHom}{\underline{Hom}}

\DeclareMathOperator{\Ext}{Ext}
\DeclareMathOperator{\gExt}{\underline{Ext}}
\DeclareMathOperator{\Tor}{Tor}
\DeclareMathOperator{\RHom}{RHom}
\DeclareMathOperator{\HH}{H}
\DeclareMathOperator{\RgHom}{\uR\underline{Hom}}
\newcommand{\Lotimes}{\otimes^{\uL}}

\DeclareMathOperator{\Ann}{Ann}

\DeclareMathOperator{\fdim}{flat. dim}

\DeclareMathOperator{\modOp}{mod}
\let\mod\relax
\newcommand{\mod}[1]{\modOp(#1)}
\DeclareMathOperator{\ModOp}{Mod}
\newcommand{\Mod}[1]{\ModOp(#1)}
\DeclareMathOperator{\GrOp}{Gr}
\newcommand{\Gr}[1]{\GrOp(#1)}
\DeclareMathOperator{\grOp}{gr}
\newcommand{\gr}[1]{\grOp(#1)}

\newcommand{\DbGr}[1]{\uD^{\tb}(\Gr{#1})}

\newcommand{\DbMod}[1]{\uD^{\tb}(\Mod{#1})}
\newcommand{\Dbmod}[1]{\uD^{\tb}(\mod{#1})}

\makeatletter
\newcommand{\raisemath}[1]{\mathpalette{\raisem@th{#1}}}
\newcommand{\raisem@th}[3]{\raisebox{#1}{$#2#3$}}
\makeatother

\newcommand\myprintbibliography{%
    \begingroup
    \singlespacing
    \small
    \sloppy\hbadness 10000\relax
    \bibliographystyle{amsalpha}
    \bibliography{refs}
    \endgroup
}

\usepackage{enumitem}
\setlist{nosep}
\setlist{leftmargin=0pt,labelwidth=0pt,
  labelsep=\fontdimen2\font,itemindent=!,align=left}
\setlist[1]{labelindent=\parindent}
\setlist[enumerate,1]{label=(\arabic*)}
\setlist[2]{labelindent=2\parindent}
\setlist[enumerate,2]{label=(\roman*)}

\usepackage{varioref}
\usepackage[draft=false]{hyperref}
\usepackage{orcidlink}
\usepackage[capitalise,nameinlink,noabbrev]{cleveref}
\usepackage{crossreftools}

\crefname{enumi}{}{}
\crefname{diagram}{diagram}{diagrams}
\crefname{equation}{}{}
\AtBeginDocument{\let\ref\relax\let\ref\Cref}
\makeatletter
\newcommand{\enumilabel}[2]{%
    \phantomsection
    #1\protected@edef\cref@currentlabel{[enumi][][]#1}\label[enumi]{#2}%
}
\makeatother

\usepackage{booktabs}
\usepackage{makecell}
\usepackage{multirow}
\usepackage{caption}
\makeatletter
\numberwithin{table}{section}
\AtEndPreamble{\renewcommand\c@table\c@theorem}
\makeatother

\newtheorem{theorem}{Theorem}[section]
\newtheorem{lemma}[theorem]{Lemma}
\AddToHook{env/lemma/begin}{\crefalias{theorem}{lemma}}
\newtheorem{proposition}[theorem]{Proposition}
\AddToHook{env/proposition/begin}{\crefalias{theorem}{proposition}}
\AddToHook{env/corollary/begin}{\crefalias{theorem}{corollary}}
\theoremstyle{definition}
\newtheorem{definition}[theorem]{Definition}
\AddToHook{env/definition/begin}{\crefalias{theorem}{definition}}

\AddToHook{env/example/begin}{\crefalias{theorem}{example}}

\theoremstyle{remark}

\AddToHook{env/remark/begin}{\crefalias{theorem}{remark}}
\numberwithin{equation}{section}
\newtheorem{conjecture}[theorem]{Conjecture}
\AddToHook{env/conjecture/begin}{\crefalias{theorem}{conjecture}}

\title{Noetherian Artin--Schelter regular algebras are domains}

\author{Zeyu Chen}
\address{School of Mathematical Sciences, Zhejiang University, Hangzhou 310058, China}
\email{zeyu98.chen@gmail.com}

\author{Silu Liu}
\address{School of Mathematical Sciences, Shanghai Jiao Tong University, Shanghai 200240, China}
\email{liusilu@sjtu.edu.cn}
\thanks{The second author is supported by the National Natural Science Foundation of China (No. 12131015).}

\subjclass[2020]{16E65, 16N60, 16W50}

\keywords{Artin--Schelter regular algebra, dualizing complex}

\begin{document}

\begin{abstract}
    We prove that every noetherian Artin--Schelter regular algebra is a domain. The proof is based on the work of Yekutieli--Zhang on the behavior of dualizing complexes under localizations.
\end{abstract}

\maketitle

\section{Introduction}

Artin and Schelter introduced the notion of a regular graded algebra in \cite{AS87} as a noncommutative analogue of polynomial algebras. They initiated the classification in global dimension $3$, which was completed by Artin, Tate and Van den Bergh in \cite{ATV90,ATV91} under the degree-one generation hypothesis. Artin, Tate and Van den Bergh made the following conjecture.

\begin{conjecture}\cite{ATV91}
    All Artin--Schelter regular algebras are noetherian domains.
\end{conjecture}

They proved that noetherian Artin--Schelter regular algebras are domains if their global and GK dimensions are equal and both are at most $4$ \cite[Theorem 3.9]{ATV91}. Later Stafford and Zhang proved that noetherian PI (in fact, FBN) Artin--Schelter regular algebras are domains and maximal orders in their classical quotient rings \cite[Corollary 1.2]{SZ94}. Reyes and Rogalski gave a criterion for the domain property of Koszul algebras \cite[Theorem 1.3]{RR24}, pointing out that the domain conjecture was completely open. In this manuscript we prove the conjecture of Artin--Tate--Van den Bergh under the noetherian hypothesis.

\begin{theorem}\label{thm:domain}
    Let $A$ be a noetherian connected graded Artin--Schelter regular algebra. Then $A$ is a domain. 
\end{theorem}

The proof of \cref{thm:domain} relies primarily on existing techniques. To be precise, the key ingredients are the results of Yekutieli and Zhang on the behavior of dualizing complexes under finite homomorphisms \cite{YZ99} and localizations \cite{YZ06}. \cref{lem:flat-dim} identifies the unique non-vanishing cohomological degree with the flat dimension of $Q(A/\pp)$ as a left $A$-module. It follows that such an algebra is a semiprime ring. As pointed out by Reyes and Rogalski \cite{RR24}, a similar argument of \cite[Theorem 3.2]{BHM82} shows that, for noetherian connected graded algebras of finite global dimension, being semiprime is the same as being a domain.

\subsection*{AI Statement and Acknowledgment}

The main result is obtained by Antigravity. This manuscript is not intended for publication in a traditional mathematics journal. The authors thank Xu-Yang Chen \orcidlink{0009-0008-5946-9555}
(\href{mailto:xuyangchen21@m.fudan.edu.cn}
{\nolinkurl{xuyangchen21@m.fudan.edu.cn}})
for pointing out \cref{lem:flat-dim}. The authors decide to share this manuscript with everyone interested in this problem, and take full responsibility for mathematical content in this manuscript.

\section{Preliminaries}

Throughout this manuscript, $k$ is a field with no further assumptions. Bimodules over $k$-algebras are all $k$-central. All $A$-modules are right modules unless otherwise stated, and left modules are identified with $\opp A$-modules. Noetherian rings and algebras refer to rings and algebras that are both left and right noetherian. The enveloping algebra of $A$ is denoted by $A^e=A\otimes_k \opp A$.

An \dfn{$\NN$-graded $k$-algebra} is a $\ZZ$-graded $k$-algebra $A=\bigoplus_{i\in \ZZ} A_i$, where $A_i=0$ for all $i<0$. An $\NN$-graded $k$-algebra $A$ is \dfn{locally finite} if $\dim_k(A_i)<\infty$ for all $i$, and is \dfn{connected} if $A_0=k$.

For graded $A$-modules $M$ and $N$, a graded $A$-module morphism $f: M\to N$ is \dfn{of degree $d$} if $f(M_i)\subseteq N_{i+d}$. The category of graded $A$-modules with morphisms of degree $0$ is denoted by $\Gr A$, and $\gr A$ is the full subcategory of $\Gr A$ consisting of finitely generated graded $A$-modules.

For a graded $A$-module $M$, $M(n)$ is the $n$-th \dfn{shift module} of $M$ with $M(n)_i=M_{n+i}$. For $M$, $N\in\Gr A$, the graded Hom functor is defined as
\[\gHom_A(M,N):=\bigoplus_{n\in \ZZ}\Hom_{\Gr A}(M,N(n)).\]
The derived functor of $\gHom$ is denoted by $\RgHom$.

For convenience, following \cite{RR22}, we drop the requirement on Gelfand--Kirillov (GK) dimensions. For noetherian connected graded Artin--Schelter regular algebras, the requirement on GK-dimension is automatically satisfied \cite[Theorem 0.3]{SZ97}.

\begin{definition}
    Let $A$ be a connected graded $k$-algebra. Then $A$ is called an \dfn{Artin--Schelter regular algebra of dimension $d$} if 
    \begin{enumerate}
        \item $A$ has finite global dimension $d$;
        \item $\gExt_A^i(k,A)\cong
            \begin{cases}
                0, & i\neq d;\\
                k(\ell), & i=d.
            \end{cases}$
    \end{enumerate}
\end{definition}

\begin{definition}
    Let $A$ be a noetherian $k$-algebra. A complex $\Omega_A\in\DbMod {A^e}$ is called a \dfn{dualizing complex} over $A$ if
    \begin{enumerate}
        \item $\Omega_A$ has finite injective dimension over both $A$ and $\opp A$;
        \item each cohomology module $\HH^i(\Omega_A)$ is finitely generated on both sides;
        \item the canonical morphisms
        \[A\longrightarrow \RHom_A(\Omega_A,\Omega_A)\]
        and
        \[A\longrightarrow \RHom_{\opp A}
        (\Omega_A,\Omega_A)\]
        are isomorphisms in $\DbMod{A^e}$.
    \end{enumerate}
\end{definition}

The notion of a graded dualizing complex is defined similarly in the graded setting.

Let $A$ be a noetherian connected graded algebra, and let $\mm=A_{\geq 1}$. The \dfn{torsion functor} is defined as
\[\Gamma_{\mm}(M)=\{x\in M\mid xA_{\geq n}=0
\text{ for some }n\geq 1\}.\]
The right derived functor of $\Gamma_{\mm}$ is denoted by $\uR\Gamma_{\mm}$. The corresponding functors for left $A$-modules are denoted by $\Gamma_{\opp\mm}$ and $\uR\Gamma_{\opp\mm}$, respectively.

A graded dualizing complex $\Omega_A$ is called \dfn{balanced} if in $\DbGr{A^e}$,
\[\uR\Gamma_{\mm}(\Omega_A) \cong D(A) \cong
\uR\Gamma_{\opp\mm}(\Omega_A),\]
where $D(-):=\gHom_k(-,k)$ is the Matlis duality functor. Note that a balanced dualizing complex over a noetherian connected graded algebra is also a dualizing complex in the ungraded sense after forgetting the grading \cite[Corollary 6.7]{YZ99}.

If $A$ is a noetherian connected graded Artin--Schelter regular algebra of dimension $d$, then $A$ admits a balanced dualizing complex of the form $\Omega_A\cong\omega_A[d]$, where $\omega_A$ is a graded invertible $A$-bimodule \cite{YZ06}.

\section{Main results}

For a noetherian semiprime ring $A$, $Q(A)$ refers to the classical quotient ring of $A$. Note that $Q(A)$ is a flat $A$-module on both sides \cite[Proposition 2.1.16]{MR01}.

\begin{proposition}\cite[Lemmas 4.1 $\&$ 4.8]{YZ06}
    Let $A$ be a noetherian connected graded prime algebra with a balanced dualizing complex $\Omega_A$, and let $Q=Q(A)$. Then the canonical morphisms
    \[Q\otimes_A\Omega_A \longrightarrow Q\otimes_A\Omega_A\otimes_A Q
    \longleftarrow \Omega_A\otimes_A Q\]
    are quasi-isomorphisms. Moreover,
    \[\Omega_Q:=Q\otimes_A\Omega_A\otimes_A Q\]
    is a dualizing complex over $Q$.
\end{proposition}

Since $Q$ is artinian simple \cite[Theorem 2.3.6]{MR01}, every dualizing complex over $Q$ is isomorphic to a cohomological shift of an invertible $Q$-bimodule (see the discussion preceding
\cite[Proposition 4.2]{YZ06}). Consequently, there exist an integer $n$ and an invertible $Q$-bimodule $\omega_Q$ such that $\Omega_Q\cong\omega_Q[n]$.

\begin{proposition}\cite[Theorem 4.16]{YZ99}\label{prop:bdc-quotient}
    Let $f: A\to B$ be a finite homomorphism of noetherian connected graded algebras. Suppose that $A$ admits a balanced dualizing complex $\Omega_A$. Then $B$ admits a balanced dualizing complex $\Omega_B$ such that there are isomorphisms
    \[\Omega_B\cong\RgHom_A(B,\Omega_A)\cong
    \RgHom_{\opp A}(B,\Omega_A)\]
    in the derived category of graded $A$-$A$-bimodules.
\end{proposition}

See the discussion before \cite[Proposition 4.2]{YZ06} for the following lemma.

\begin{lemma}
    Let $\pp$ be a graded prime ideal of a noetherian Artin--Schelter regular algebra $A$, and let $Q=Q(A/\pp)$. Then there exists a unique integer $\zeta(\pp)$ such that 
    \[\RHom_A(A/\pp,\omega_A)\otimes_{A/\pp}Q\cong \omega_Q[-\zeta(\pp)].\]
\end{lemma}

\begin{lemma}\label{lem:flat-dim}
    Let $A$ be a noetherian Artin--Schelter regular algebra. Let $\pp$ be a graded prime ideal of $A$.
    Then $\zeta(\pp)=\fdim_{\opp A}(Q)$, where $Q=Q(A/\pp)$.
\end{lemma}

\begin{proof}
    For any $M\in\mod A$, in $\Dbmod Q$
    \begin{align*}
    \RHom_A(A/\pp, M\otimes_A \omega_A)\otimes_{A/\pp} Q
    &\cong M\Lotimes_A\RHom_A(A/\pp, \omega_A)\otimes_{A/\pp} Q\\
    &\cong M\Lotimes_A \omega_Q [-\zeta(\pp)]\\
    &\cong M\Lotimes_A Q\otimes_Q \omega_Q [-\zeta(\pp)].
    \end{align*}
    By taking cohomology, in $\mod Q$
    \begin{equation}\label{eq:flat-dim}
    \Tor_{i}^A(M, Q)
    \cong \Ext^{\zeta(\pp)-i}_A(A/\pp, M\otimes_A\omega_A)\otimes_{A/\pp}\omega_Q^{-1}.
    \end{equation}
    It follows that $\fdim_{\opp A}(Q)\leq \zeta(\pp)$.
    On the other hand, take $M=A/\pp\otimes_A\omega_A^{-1}$ in \ref{eq:flat-dim}. Then
    \[\Tor_{\zeta(\pp)}^A(M, Q)\cong \Hom_A(A/\pp, A/\pp)\otimes_{A/\pp}\omega_Q^{-1}\cong \omega_Q^{-1}\neq 0.\]
    Therefore $\fdim_{\opp A}(Q)=\zeta(\pp)$.
\end{proof}

\begin{lemma}\label{lem:prime-ideal}
    Let $A$ be a noetherian $\ZZ$-graded ring, and let $M$ be a nonzero graded $A$-bimodule that is finitely generated as a left $A$-module. Then there exists a graded prime ideal $\pp\supseteq \Ann_r(M)$ such that
    \[\Hom_A(A/\pp,M)\otimes_{A/\pp} Q\neq 0,\]
    where $Q=Q(A/\pp)$.
\end{lemma}

\begin{proof}
    Take a nonzero graded subbimodule $N$ of $M$ such that $\pp=\Ann_r(N)$ is maximal. If $\aa$, $\bb$ are graded ideals of $A$ such that $\aa\bb\subseteq \pp$ with $\aa\nsubseteq\pp$, then by definition $N\aa\neq 0$. Moreover both $\pp$ and $\bb$ are contained in $\Ann_r(N\aa)$. The choice of $N$ implies that $\pp=\Ann_r(N\aa)\supseteq \bb$. Therefore $\pp$ is a graded prime ideal.

    Following \cite[Proposition 3.1]{ATV91}, choose homogeneous elements $n_1,\dotsc, n_r$ of $N$ such that $N=\sum_{1\leqslant i\leqslant r} An_i$. Then the $A/\pp$-module morphism
    \[A/\pp\to N^{\oplus r}, \quad \overline{a}\mapsto (n_1a,\dotsc, n_ra)\]
    is injective. Hence $N\otimes_{A/\pp}Q\neq 0$. 
    Note that $\Hom_A(A/\pp, M)\cong \{m\in M\mid m\pp=0\}$. Therefore there is an $A/\pp$-module embedding 
    \[N\hookrightarrow \Hom_A(A/\pp, M),\quad n \mapsto [\overline{a}\mapsto na].\]
    The conclusion follows by applying $-\otimes_{A/\pp} Q$ to the embedding.
\end{proof}

\begin{proposition}\label{prop:semiprime}
    Noetherian Artin--Schelter regular algebras are semiprime rings.
\end{proposition}

\begin{proof}
    Let $A$ be such an algebra. First, note that a $\ZZ$-graded ring is semiprime if and only if it has no nonzero square-zero graded ideal \cite[Proposition 5.2.6]{NV04}. Suppose on the contrary that $A$ has such an ideal, say $I$. \cref{lem:prime-ideal} implies that there exists a graded prime ideal $\pp\supseteq \Ann_r(I)$ such that $\Hom_A(A/\pp, I)\otimes_{A/\pp}Q\neq 0$, where $Q=Q(A/\pp)$. Since $I\subseteq A$, we conclude that $\Hom_A(A/\pp, A)\otimes_{A/\pp}Q\neq 0$. Since $\omega_A$ is a progenerator of $\mod A$, we further obtain that 
    $\Hom_A(A/\pp,\omega_A)\otimes_{A/\pp}Q\neq 0$. It follows that $\zeta(\pp)=0$, and \cref{lem:flat-dim} implies that $-\otimes_A Q$ is exact. 
    
    Let $K=\{x\in I\mid x\pp=0\}$. Then $K\cong \Hom_A(A/\pp,I)$. Since $K\pp=0$, it follows that
    \[K\otimes_A Q\cong K\otimes_A A/\pp\otimes_{A/\pp} Q\cong K/K\pp\otimes_{A/\pp} Q=K \otimes_{A/\pp} Q\neq 0.\] 
    Applying $-\otimes_A Q$ to $\iota: K\hookrightarrow A$ gives $\iota\otimes_A \id_Q: K\otimes_A Q \hookrightarrow Q$. However, $K\subseteq I\subseteq \pp$ yields that $\im(\iota\otimes_A \id_Q)=0$, a contradiction. Therefore, $A$ is semiprime.
\end{proof}

\cref{thm:domain} follows immediately from \cref{prop:semiprime} and the following lemma, which is well-known to experts. As pointed out in \cite{RR24}, it can be deduced directly from \cite{BHM82}. A short proof is contained here for convenience.

\begin{lemma}
    Let $A$ be a noetherian connected graded algebra of finite global dimension. Then $A/N$ is a domain, where $N$ is the prime radical of $A$. Consequently, $A$ is a domain if and only if $A$ is a prime ring, if and only if $A$ is a semiprime ring.
\end{lemma}

\begin{proof}
    By \cite[Proposition 5.2.6]{NV04}, $B=A/N$ is a connected graded semiprime algebra. Note that $Q=Q(B)$ is an artinian semisimple ring. Let $\rho$ be the reduced rank over $A$. Then for any $M\in \mod B$, $\rho(M)=\ell _Q(M\otimes_B Q)$, where $\ell_Q$ denotes composition length as a $Q$-module. By the additivity of $\rho$ \cite[Lemma 4.1.2]{MR01}, 
    \[\rho(A)\geqslant \rho(B)=\ell_Q(Q)>0.\]

    Let $b$ be a nonzero homogeneous element of $B$. Then $bB$ has a finite free resolution of $A$-modules. Again by the additivity of $\rho$, we conclude that $\rho(bB)$ is an integer multiple of $\rho(A)$. On the other hand, since $B\hookrightarrow Q$, we conclude that $bQ\neq 0$. It follows that  
    \[0<\rho(bB)=\ell_Q(bQ)\leqslant \ell_Q(Q)=\rho(B)\leqslant \rho(A).\]
    Therefore $\rho(bB)=\rho(B)=\rho(A)$, which implies that $bQ=Q$. So $B$ is a graded domain, hence a domain.
\end{proof}

\myprintbibliography


@article {ATV91,
    AUTHOR = {Artin, M. and Tate, J. and {Van den Bergh}, M.},
     TITLE = {Modules over regular algebras of dimension {$3$}},
   JOURNAL = {Invent. Math.},
  FJOURNAL = {Inventiones Mathematicae},
    VOLUME = {106},
      YEAR = {1991},
    NUMBER = {2},
     PAGES = {335--388},
      ISSN = {0020-9910,1432-1297},
   MRCLASS = {16W50 (14H52 16E10)},
  MRNUMBER = {1128218},
MRREVIEWER = {G\"unter\ R.\ Krause},
       DOI = {10.1007/BF01243916},
       URL = {https://doi.org/10.1007/BF01243916},
}

@article {RR22,
    AUTHOR = {Reyes, M. L. and Rogalski, D.},
     TITLE = {Graded twisted {C}alabi-{Y}au algebras are generalized
              {A}rtin-{S}chelter regular},
   JOURNAL = {Nagoya Math. J.},
  FJOURNAL = {Nagoya Mathematical Journal},
    VOLUME = {245},
      YEAR = {2022},
     PAGES = {100--153},
      ISSN = {0027-7630,2152-6842},
   MRCLASS = {16E65 (16P40 16S38 16W50)},
  MRNUMBER = {4413364},
MRREVIEWER = {Xiaolan\ Yu},
       DOI = {10.1017/nmj.2020.32},
       URL = {https://doi.org/10.1017/nmj.2020.32},
}

@incollection {ATV90,
    AUTHOR = {Artin, M. and Tate, J. and {Van den Bergh}, M.},
     TITLE = {Some algebras associated to automorphisms of elliptic curves},
 BOOKTITLE = {The {G}rothendieck {F}estschrift, {V}ol.\ {I}},
    SERIES = {Progr. Math.},
    VOLUME = {86},
     PAGES = {33--85},
 PUBLISHER = {Birkh\"auser Boston, Boston, MA},
      YEAR = {1990},
      ISBN = {0-8176-3427-4},
   MRCLASS = {14A22 (14H52 16E10 16W50)},
  MRNUMBER = {1086882},
MRREVIEWER = {S.\ Paul\ Smith},
}

@article {AS87,
    AUTHOR = {Artin, M. and Schelter, W. F.},
     TITLE = {Graded algebras of global dimension {$3$}},
   JOURNAL = {Adv. in Math.},
  FJOURNAL = {Advances in Mathematics},
    VOLUME = {66},
      YEAR = {1987},
    NUMBER = {2},
     PAGES = {171--216},
      ISSN = {0001-8708},
   MRCLASS = {16A03 (16A48)},
  MRNUMBER = {917738},
MRREVIEWER = {Jean-Pierre\ van Deuren},
       DOI = {10.1016/0001-8708(87)90034-X},
       URL = {https://doi.org/10.1016/0001-8708(87)90034-X},
}

@article {YZ06,
    AUTHOR = {Yekutieli, A. and Zhang, J. J.},
     TITLE = {Homological transcendence degree},
   JOURNAL = {Proc. London Math. Soc. (3)},
  FJOURNAL = {Proceedings of the London Mathematical Society. Third Series},
    VOLUME = {93},
      YEAR = {2006},
    NUMBER = {1},
     PAGES = {105--137},
      ISSN = {0024-6115,1460-244X},
   MRCLASS = {12E15 (16K40)},
  MRNUMBER = {2235944},
MRREVIEWER = {Jairo\ Z.\ Gon\c calves},
       DOI = {10.1017/S0024611505015698},
       URL = {https://doi.org/10.1017/S0024611505015698},
}

@book {MR01,
    AUTHOR = {McConnell, J. C. and Robson, J. C.},
     TITLE = {Noncommutative {N}oetherian rings},
    SERIES = {Graduate Studies in Mathematics},
    VOLUME = {30},
   EDITION = {Revised},
      NOTE = {With the cooperation of L. W. Small},
 PUBLISHER = {American Mathematical Society, Providence, RI},
      YEAR = {2001},
     PAGES = {xx+636},
      ISBN = {0-8218-2169-5},
   MRCLASS = {16P40 (16-02)},
  MRNUMBER = {1811901},
       DOI = {10.1090/gsm/030},
       URL = {https://doi.org/10.1090/gsm/030},
}

@article {SZ94,
    AUTHOR = {Stafford, J. T. and Zhang, J. J.},
     TITLE = {Homological properties of (graded) {N}oetherian {${\rm PI}$}
              rings},
   JOURNAL = {J. Algebra},
  FJOURNAL = {Journal of Algebra},
    VOLUME = {168},
      YEAR = {1994},
    NUMBER = {3},
     PAGES = {988--1026},
      ISSN = {0021-8693,1090-266X},
   MRCLASS = {16R10 (16E10 16P40 16W50)},
  MRNUMBER = {1293638},
MRREVIEWER = {C.\ N\u ast\u asescu},
       DOI = {10.1006/jabr.1994.1267},
       URL = {https://doi.org/10.1006/jabr.1994.1267},
}

@article {SZ97,
    AUTHOR = {Stephenson, D. R. and Zhang, J. J.},
     TITLE = {Growth of graded {N}oetherian rings},
   JOURNAL = {Proc. Amer. Math. Soc.},
  FJOURNAL = {Proceedings of the American Mathematical Society},
    VOLUME = {125},
      YEAR = {1997},
    NUMBER = {6},
     PAGES = {1593--1605},
      ISSN = {0002-9939,1088-6826},
   MRCLASS = {16P90 (16E10 16P40 16W50)},
  MRNUMBER = {1371143},
MRREVIEWER = {Martha\ K.\ Smith},
       DOI = {10.1090/S0002-9939-97-03752-0},
       URL = {https://doi.org/10.1090/S0002-9939-97-03752-0},
}

@article {YZ99,
    AUTHOR = {Yekutieli, A. and Zhang, J. J.},
     TITLE = {Rings with {A}uslander dualizing complexes},
   JOURNAL = {J. Algebra},
  FJOURNAL = {Journal of Algebra},
    VOLUME = {213},
      YEAR = {1999},
    NUMBER = {1},
     PAGES = {1--51},
      ISSN = {0021-8693,1090-266X},
   MRCLASS = {16E30},
  MRNUMBER = {1674648},
MRREVIEWER = {Peter\ J\o rgensen},
       DOI = {10.1006/jabr.1998.7657},
       URL = {https://doi.org/10.1006/jabr.1998.7657},
}

@book {NV04,
    AUTHOR = {{N\u ast\u asescu}, C. and {Van Oystaeyen}, F.},
     TITLE = {Methods of graded rings},
    SERIES = {Lecture Notes in Mathematics},
    VOLUME = {1836},
 PUBLISHER = {Springer-Verlag, Berlin},
      YEAR = {2004},
     PAGES = {xiv+304},
      ISBN = {3-540-20746-5},
   MRCLASS = {16W50 (16-02)},
  MRNUMBER = {2046303},
MRREVIEWER = {Blas\ Torrecillas Jover},
       DOI = {10.1007/b94904},
       URL = {https://doi.org/10.1007/b94904},
}

@article {BHM82,
    AUTHOR = {Brown, K. A. and Hajarnavis, C. R. and MacEacharn, A. B.},
     TITLE = {Noetherian rings of finite global dimension},
   JOURNAL = {Proc. London Math. Soc. (3)},
  FJOURNAL = {Proceedings of the London Mathematical Society. Third Series},
    VOLUME = {44},
      YEAR = {1982},
    NUMBER = {2},
     PAGES = {349--371},
      ISSN = {0024-6115,1460-244X},
   MRCLASS = {16A33},
  MRNUMBER = {647437},
MRREVIEWER = {J.\ E.\ Roseblade},
       DOI = {10.1112/plms/s3-44.2.349},
       URL = {https://doi.org/10.1112/plms/s3-44.2.349},
}

@misc{RR24,
        title={The domain and prime properties for {Koszul} rings and algebras}, 
       author={Reyes, M. L. and Rogalski, D.},
         year={2024},
howpublished = {arXiv:2407.13119}
}
\end{document}